\documentclass[11pt]{article}
\usepackage[T1]{fontenc}
\usepackage{lmodern,microtype}
\usepackage{amsmath,amssymb,amsthm,mathtools}
\usepackage[a4paper,margin=28mm]{geometry}
\usepackage{booktabs,array,longtable}
\usepackage[colorlinks=true,linkcolor=blue!50!black,citecolor=blue!50!black,urlcolor=blue!50!black]{hyperref}
\usepackage{xcolor,tikz,graphicx}
\usetikzlibrary{arrows.meta,positioning}
\usepackage{enumitem}
\usepackage{placeins,needspace}
\usepackage{comment}
\hypersetup{pdftitle={Goldblatt--Thomason Theorems for Finite-Variable Modal Languages},pdfauthor={Qianli}}
\setlist[enumerate]{itemsep=3pt,topsep=5pt}
\newtheorem{theorem}{Theorem}[section]
\newtheorem{proposition}[theorem]{Proposition}
\newtheorem{lemma}[theorem]{Lemma}
\newtheorem{corollary}[theorem]{Corollary}
\theoremstyle{definition}
\newtheorem{definition}[theorem]{Definition}

\newcommand{\F}{\mathfrak F}
\newcommand{\G}{\mathfrak G}
\newcommand{\A}{\mathfrak A}
\newcommand{\B}{\mathfrak B}
\newcommand{\K}{\mathcal K}
\newcommand{\V}{\mathcal V}
\newcommand{\Ln}{\mathcal L_n}

\newcommand{\Pow}{\mathcal P}
\newcommand{\ue}{\operatorname{ue}}
\newcommand{\Uf}{\operatorname{Uf}}
\newcommand{\Fr}{\operatorname{Fr}}
\newcommand{\Th}{\operatorname{Th}}

\newcommand{\rk}{\operatorname{vr}}
\newcommand{\U}{\mathsf U}
\newcommand{\E}{\mathsf E}
\newcommand{\M}{\mathcal{M}}
\newcommand{\qceil}[1]{\left\lceil #1\right\rceil}

\DeclareMathOperator{\HSP}{HSP}

\title{Goldblatt--Thomason Theorems for Finite-Variable Modal Languages}
\author{Qianli Zeng}
\date{}
\begin{document}
\maketitle

\begin{abstract}
We first present a simple observation: an analogue of the Goldblatt--Thomason theorem for elementary classes of frames definable by modal theories whose formulas contain at most $n$ propositional variables. Reflection of ultrafilter extensions is replaced by reflection of the canonical frames of subalgebras generated by at most $n$ elements. Analogous characterizations are given for the universal modality and for relative definability on finite frames. 

A modally definable class is definable by 0-variable/variable-free formulas if and only if it reflects surjective bounded morphisms, answering a question of Goldblatt about constant modal logics. We distinguish definability by theories from definability by single formulas and give a counterexample to a recent conjecture of van Benthem, ten Cate and Yang. 

As applications, we recover exact variable bounds for several familiar frame conditions and obtain bounds for height-dependent branching and cluster size. 

We show that variable minimization is undecidable even when both a first-order and a modal definition are there.
\end{abstract}

\section{Introduction}

A class of Kripke frames is modally definable if it consists of
the frames on which some set of modal formulas is valid.
The Goldblatt--Thomason theorem \cite{GoldblattThomason1975}
states that an elementary class of frames is modally definable
if and only if it is closed under generated subframes,
disjoint unions and surjective bounded morphic images,
and reflects ultrafilter extensions.
We consider the corresponding question when only a finite
number of propositional variables is available.

Let $\Ln$ be the set of modal formulas containing at most
$n$ distinct propositional variables.
For a theory $\Sigma$, let $\Fr(\Sigma)$ be the class of
frames validating $\Sigma$.
A class $\K$ is $\Ln$-definable if $\K=\Fr(\Sigma)$
for some $\Sigma\subseteq\Ln$.
The bound applies to each formula of $\Sigma$.
By renaming variables we may work throughout with
$P_n=\{p_1,\ldots,p_n\}$.

The problem of minimizing the number of propositional
variables in a formula with a given first-order correspondent
was studied by Vakarelov \cite{Vakarelov2003}, who obtained
exact bounds for bounded branching and generalized
Church--Rosser conditions.
Iliev \cite{Iliev2025} obtained corresponding bounds for
density and width.
(They also study Sahlqvist formulas.)
Balbiani et al.\ \cite{BalbianiEtAl2022} introduce games
that also address other syntactic resources, including
formula length and modal depth.

Our approach differs from theirs in three respects.
First, we give a general characterization of finite-variable
frame definability.
Second, we consider definability by theories rather than
single formulas, although some of their constructions
already apply to theories.
Third, we give an algebraic account.

Our starting point is the observation that, under a valuation, the value
of an $n$-variable formula belongs to the modal subalgebra of the complex
algebra generated by the values of its variables. Applying the duality
used in the proof of the Goldblatt--Thomason theorem gives a frame
construction, which we call an $n$-localization. Reflection of these
localizations replaces reflection of ultrafilter extensions
(Section~\ref{sec:gt}). We also give versions of the theorem for the
universal modality (Section~\ref{app:global}) and for relative
definability on finite frames (Section~\ref{sec:finite-relative}).
As examples, in Section~\ref{sec:compression}, the characterizations
yield lower bounds for arbitrary defining theories, including already
known bounds for branching, common successors, density and width.
We also consider cluster size and height-dependent branching.

In Section~\ref{sec:variable-free}, we show that a modally definable class admits
a variable-free definition if and only if it reflects surjective bounded
morphisms, answering a question posed by Goldblatt \cite{Goldblatt2006}
about Kripke-complete constant logics. There is a distinction between
the number of variables required by a defining theory and by a single
defining formula (Section~\ref{sec:theory-formula}). In particular, we
give a counterexample to a finite-definability conjecture of van Benthem,
ten Cate and Yang \cite[Section~5.1]{vanBenthemTenCateYang2026}.

The problem of finding the least number of variables required to define
a class is undecidable even when a first-order sentence and a modal
formula defining that class are both given (Section~\ref{sec:undec}).

\section{Modal algebras and localization}\label{sec:prelim}
All frames are assumed to be nonempty and all classes are closed under isomorphism.
We use the basic modal language with $\bot$, Boolean connectives and
$\Diamond$; $\Box\phi=\neg\Diamond\neg\phi$. Empty conjunctions and disjunctions denote $\top$ and $\bot$, respectively. For a frame $\F=(W,R)$,
$\F\models\phi$ means that $\phi$ holds at every point under every
valuation $V$ of the variables by subsets of $W$. We write $\Th_n(\K)$
for the formulas of $\Ln$ valid on every member of $\K$.

A map $f:(W,R)\to(W',R')$ is bounded if $xRy$ implies $f(x)R'f(y)$
and $f(x)R'z$ implies $xRy$ for some $y$ with $f(y)=z$. A generated
subframe has a domain closed under successors. Validity is preserved
under generated subframes, arbitrary nonempty disjoint unions and
surjective bounded morphisms \cite{Blackburn2001}.

A modal algebra is a Boolean algebra with a normal finitely additive
operator $d$. The complex algebra of $\F$ is
\[
 \F^+=(\Pow(W),\cap,\cup,\neg,\varnothing,W,d_R),\qquad
 d_R X=\{x:\exists y\in X\;xRy\}.
\]
If $\A$ is a nontrivial modal algebra, its canonical frame $\A_+$ has
the ultrafilters of $\A$ as points, and $uR_dv$ iff $da\in u$ for every
$a\in v$. The ultrafilter extension of $\F$ is $\ue\F=(\F^+)_+$.
By the J\'onsson--Tarski representation theorem \cite{JonssonTarski1951,JonssonTarski1952},
$a\mapsto\widehat a=\{u:a\in u\}$ embeds $\A$ into $(\A_+)^+$.
An injective modal homomorphism dualizes to a surjective bounded morphism;
a surjective homomorphism dualizes to an embedding onto a generated
subframe. Also $(\biguplus_i\F_i)^+\cong\prod_i\F_i^+$.
These facts are in the usual algebraic proof of the
Goldblatt--Thomason theorem \cite{Blackburn2001}.

\begin{definition}\label{def:local}
For $S\subseteq\Pow(W)$ let $\A_S=\langle S\rangle_{\F^+}$ be the
modal subalgebra generated by $S$, including the Boolean constants.
The frame $\F_S=(\A_S)_+$ is an $n$-\emph{localization} of $\F$ if
$|S|\le n$. We say that $\K$ reflects $n$-localizations if, for every $\F$,
\[
 (\forall S\subseteq\Pow(W)\ (|S|\le n\Rightarrow\F_S\in\K))
 \quad\Longrightarrow\quad\F\in\K.
\]
\end{definition}

In particular $\F_\varnothing$ is the only zero-localization. The
inclusion $\A_S\hookrightarrow\F^+$ induces the bounded surjection
\begin{equation}\label{eq:restriction}
 \ue\F\twoheadrightarrow\F_S,\qquad u\mapsto u\cap A_S.
\end{equation}
For $S=\{X_1,\ldots,X_j\}$, the elements of $\A_S$ are exactly the truth
sets of formulas in $p_1,\ldots,p_j$ under $V(p_i)=X_i$. 

\begin{lemma}\label{lem:finite-atoms}
If $\A_S$ is finite, its atoms form a partition of $W$, and $\F_S$ is
isomorphic to the frame of these atoms with $aQb$ iff $a\subseteq d_R b$.
The map $q_S$ sending a point to its atom is a surjective bounded morphism.
\end{lemma}
\begin{proof}
Every ultrafilter of a finite Boolean algebra is principal at an atom;
the canonical relation then gives the stated relation $Q$.
Since $d_R b$ belongs to $\A_S$, it is a union of atoms. Thus if any
point of $a$ has a successor in $b$, every point of $a$ has such a
successor. This gives both conditions for $q_S$ to be a bounded morphism.
\end{proof}
For finite frames the hypothesis holds for every $S$. 

For a class $\mathcal D$ of frames and $\K\subseteq\mathcal D$, a theory $\Sigma$ defines $\K$ \emph{relative to} $\mathcal D$ if $\K=\mathcal D\cap\Fr(\Sigma)$. 

\section{Goldblatt--Thomason theorems with finitely many variables}\label{sec:gt}

\subsection{The basic modal language}
\begin{lemma}\label{lem:small}
Let $\V$ be a variety of modal algebras. A modal algebra $\A$ satisfies
all identities of $\V$ in at most $n$ variables iff every subalgebra of
$\A$ generated by at most $n$ elements belongs to $\V$.
\end{lemma}
\begin{proof}
Suppose the identities hold in $\A$, and let $\B$ be generated by
$b_1,\ldots,b_j$, $j\le n$. Given an identity $s=t$ of $\V$ and an
assignment of its variables to $\B$, each assigned element is of the
form $r_i(b_1,\ldots,b_j)$. Substitute the terms $r_i$ for the variables
in $s=t$. The resulting identity belongs to the $n$-variable identities
of $\V$ and holds in $\A$, hence the original identity holds under the
assignment in $\B$. Thus $\B\in\V$. Conversely, evaluate any identity
in at most $n$ variables in the subalgebra generated by the assigned
elements. 
\end{proof}

This is a standard observation in universal algebra \cite{JonssonMcNultyQuackenbush1975}.

\begin{proposition}\label{prop:necessity}
Every $\Ln$-definable class reflects $n$-localizations.
\end{proposition}
\begin{proof}
Let $\K=\Fr(\Sigma)$, $\Sigma\subseteq\Ln$, and $\F\notin\K$.
Choose a valuation under which some $\phi\in\Sigma$ has value $a\ne1$
in $\F^+$, and let $S$ be the values of the variables of $\phi$.
Then $a\in A_S$ and $|S|\le n$. Under the canonical valuation on
$\F_S$, the value of $\phi$ is $\widehat a\ne\Uf(\A_S)$, by
representation. Hence $\F_S\notin\K$.
\end{proof}

\begin{theorem}[$n$-variable Goldblatt--Thomason theorem]\label{thm:ngt}
Let $\K$ be a class of frames closed under ultrafilter extensions.
Then $\K$ is $\Ln$-definable iff it is closed under generated
subframes, arbitrary disjoint unions and surjective bounded images,
and reflects $n$-localizations.
\end{theorem}
\begin{proof}
Necessity follows from Proposition~\ref{prop:necessity} and the usual
preservation results. For sufficiency let $\V=\HSP\{\G^+:\G\in\K\}$
and suppose $\F\models\Th_n(\K)$. We may assume $\K\ne\varnothing$.
Each $n$-variable identity of $\V$ is equivalent to an $n$-variable
modal formula valid on $\K$, so it holds in $\F^+$.
By Lemma~\ref{lem:small}, $\A_S\in\V$ whenever $|S|\le n$.

By Birkhoff's theorem \cite{Birkhoff1935}, there are $\G_i\in\K$ and a subalgebra
$\B\subseteq\prod_i\G_i^+$ with a surjective homomorphism onto $\A_S$.
Taking canonical frames gives the diagram
\[
 \F_S\ \lhook\joinrel\longrightarrow\ \B_+
 \ \twoheadleftarrow\ \ue(\biguplus_i\G_i),
\]
where the first arrow is a generated embedding and the second a
bounded surjection. The disjoint union belongs to $\K$, hence so do
its ultrafilter extension, $\B_+$ and $\F_S$. As $S$ was arbitrary,
reflection gives $\F\in\K$. Thus $\K=\Fr(\Th_n(\K))$.
\end{proof}

In particular, the theorem holds for elementary classes. Indeed, an ultrafilter extension of a frame is a surjective bounded morphic image of an ultrapower of that frame \cite{Blackburn2001}. Thus, in the sufficiency direction, closure under ultrapowers and surjective bounded morphic images gives closure under ultrafilter extensions.

Reflection of ultrafilter extensions need not be stipulated separately.
If $\ue\F\in\K$, bounded-image closure and
\eqref{eq:restriction} give $\F_S\in\K$ for every $S$ of size at most
$n$. Reflection of $n$-localizations then gives $\F\in\K$.


If the ambient class $\mathcal D$ is closed under generated
subframes, disjoint unions, surjective bounded morphic images
and ultrafilter extensions, and $\K\subseteq\mathcal D$ is
closed under ultrafilter extensions, Theorem~\ref{thm:ngt}
holds relative to $\mathcal D$, with the closure and reflection
conditions restricted to $\mathcal D$. By \eqref{eq:restriction}
the localizations of frames in $\mathcal D$ remain in
$\mathcal D$, and the same proof applies. We consider finite
frames separately in Section~\ref{sec:finite-relative}.

\subsection{The universal modality}\label{app:global}
We can extend the language by the universal modality $\U$, with the
semantics
\[
(\F,V),x\models\U\phi
\quad\text{iff}\quad
(\F,V),y\models\phi\text{ for all }y\in W.
\]
Let $\E\phi:=\neg\U\neg\phi$. Validity in this language is preserved
under surjective bounded morphisms, but not in general under
generated subframes or disjoint unions. The corresponding
Goldblatt--Thomason theorem for the language without a restriction
on the number of variables is due to Goranko and Passy
\cite{GorankoPassy1992}.

On complex algebras, the operator corresponding to $\E$ is given by
$e(0)=0$ and $e(a)=1$ for $a\ne 0$. Since every Boolean subalgebra
contains $0$ and $1$, it is closed under $e$. Thus $\A_S$ has the
same underlying set as before. The canonical relation for $e$ is
universal, since every element of an ultrafilter is nonzero.
We denote the resulting localization by $\F_S^\U$, whose reduct
to the original language is $\F_S$.

\begin{theorem}\label{thm:global}
Let $\K$ be closed under ultraproducts. Then $\K$ is definable
by a theory in the universal language with at most $n$ variables per
formula iff it is closed under surjective bounded images and reflects
$n$-localizations $\F_S^\U$.
\end{theorem}
\begin{proof}
Necessity follows as in Proposition~\ref{prop:necessity}, using
the expanded algebraic signature.

For sufficiency, suppose $\F$ validates all $n$-variable formulas
in the universal language valid on $\K$. Let
$S=\{X_1,\ldots,X_j\}$, where $j\leq n$, and let $M=(\F,V)$
with $V(p_i)=X_i$. Let $\Gamma$ be the set of formulas in
$p_1,\ldots,p_j$ in the expanded language that are true at every
point of $M$.

Every finite $\Delta\subseteq\Gamma$ is globally satisfiable on
some frame in $\K$. Otherwise,
$\neg\U\bigwedge\Delta$ would be valid on $\K$ but false in $M$.
For each finite $\Delta\subseteq\Gamma$, choose a model $M_\Delta$
on a frame in $\K$ in which every formula in $\Delta$ is globally
true. Let $N$ be the ultraproduct of these models over an
ultrafilter containing
\[
\{\Delta:\gamma\in\Delta\}
\]
for each $\gamma\in\Gamma$. By \L o\'s's theorem, every formula
in $\Gamma$ is globally true in $N$, and the underlying frame
of $N$ belongs to $\K$. Let $N^*$ be a sufficiently saturated
ultrapower of $N$. Its underlying frame also belongs to $\K$.

The complete modal type of each point of $N^*$ is finitely
realizable in $M$. Otherwise, the negation of some finite
conjunction of formulas in that type would belong to $\Gamma$.
Conversely, every complete modal type finitely realizable in
$M$ is realized in $N^*$. Indeed, for each finite conjunction
$\psi$ of formulas in such a type, $\E\psi\in\Gamma$.
The result follows by saturation.

The complete modal types finitely realizable in $M$ correspond
bijectively to the ultrafilters of $\A_S$. Every element of
$\A_S$ is the truth set of a formula in $p_1,\ldots,p_j$, and
finite realizability ensures that membership in a type depends
only on the truth set of the formula in $M$. Conversely, each
ultrafilter determines a complete modal type finitely realizable
in $M$. Thus the map sending each point of $N^*$ to the
ultrafilter corresponding to its type is surjective onto $\F_S$.

The forth condition follows from the truth clause for $\Box$.
For the back condition, suppose the type of $x$ has a canonical
successor $s$. For every finite conjunction $\psi$ of formulas
in $s$, $\Diamond\psi$ belongs to the type of $x$. Hence the
conditions $Rxy$ and all formulas in $s$ are jointly finitely
satisfiable in $N^*$. By saturation, some successor of $x$
realizes $s$. The map is therefore a surjective bounded morphism.

By closure under surjective bounded morphic images,
$\F_S\in\K$. Since $S$ was arbitrary, reflection of
$n$-localizations gives $\F\in\K$.
\end{proof}

Unlike Theorem~\ref{thm:ngt}, the preceding theorem assumes
closure under ultraproducts rather than closure under ultrafilter
extensions. An alternative proof can be given using the
algebraic reduction of Goranko and Passy
\cite[Lemma~3.2]{GorankoPassy1992}.

\begin{corollary}
A class of frames is definable by variable-free formulas in the
universal language if and only if it is elementary and invariant
under surjective bounded morphisms.
\end{corollary}

\begin{proof}
Necessity follows from standard translation and the invariance
of variable-free formulas under surjective bounded morphisms.
For sufficiency, suppose $\F_\varnothing\in\K$. By
\eqref{eq:restriction}, $\F_\varnothing$ is a surjective bounded
morphic image of $\ue(\F)$. By invariance,
$\ue(\F)\in\K$. Since some ultrapower of $\F$ admits a surjective
bounded morphism onto $\ue(\F)$, invariance under
surjective bounded morphisms and elementarity give
$\F\in\K$.
The result follows from Theorem~\ref{thm:global}.
\end{proof}

For example, the existence of an edge is defined by
$\E\Diamond\top$, but is not definable in the basic modal language.

\section{0-variable definability}
\label{sec:variable-free}

\subsection{Zero-localizations}

The variable-free fragment is already expressively rich
at small modal depths, as illustrated by the counting
result in Appendix~\ref{app:counting}.

A variable-free formula has a first-order standard translation without valuation predicates. Hence every $\mathcal L_0$-definable class is elementary. Moreover, if $f:\F\twoheadrightarrow\G$ is a surjective bounded morphism, the inverse-image embedding $\G^+\hookrightarrow\F^+$ restricts to an isomorphism between their subalgebras generated by the empty set. Thus
\[
\F_\varnothing\cong\G_\varnothing.
\]
By the bounded morphism lemma, for every $\varphi\in\mathcal L_0$,
\[
\F\models\varphi
\quad\Longleftrightarrow\quad
\G\models\varphi.
\]

\begin{proposition}
\label{prop:zero-localization}
Suppose $\K$ is closed under ultrafilter extensions and surjective bounded morphic images. Then $\K$ reflects $0$-localizations if and only if it reflects ultrafilter extensions and surjective bounded morphisms.
\end{proposition}

\begin{proof}
Suppose $\K$ reflects $0$-localizations. Reflection of ultrafilter extensions follows from \eqref{eq:restriction}. If $\F\twoheadrightarrow\G$ and $\G\in\K$, then $\G_\varnothing\in\K$ by the closure assumptions and \eqref{eq:restriction}. Since $\F_\varnothing\cong\G_\varnothing$, we have $\F\in\K$.

Conversely, suppose $\K$ reflects ultrafilter extensions and surjective bounded morphisms. If $\F_\varnothing\in\K$, then $\ue\F\in\K$ by \eqref{eq:restriction}, and hence $\F\in\K$.
\end{proof}

\begin{corollary}
\label{cor:zero-gt}
A class $\K$ of frames is $\mathcal L_0$-definable if and only if it is elementary, closed under generated subframes and arbitrary disjoint unions, and invariant under surjective bounded morphisms.
\end{corollary}

\begin{proof}
Necessity follows from the preceding observations and the usual preservation results.

For sufficiency, suppose $\ue\F\in\K$. Since some ultrapower of $\F$ admits a surjective bounded morphism onto $\ue\F$, reflection of surjective bounded morphisms and elementarity give $\F\in\K$. Moreover, closure under ultrapowers and surjective bounded morphic images implies closure under ultrafilter extensions. Proposition~\ref{prop:zero-localization} and Theorem~\ref{thm:ngt} now yield the result.
\end{proof}

\subsection{Variable elimination}

We now drop the assumption of elementarity. The following finite-depth types will also be used in Section~\ref{sec:theory-formula}.

Let $\mathcal L_{n,d}$ be the language over $P_n$ restricted to modal depth at most $d$. The colour (or propositional type) of a point is the set $c\subseteq P_n$ of variables true at that point.We use the usual finite-depth modal types
(cf.\ \cite{Fine1975,GorankoOtto2007}):
\[
T_{n,0}=\mathcal P(P_n),
\qquad
T_{n,d+1}=\mathcal P(P_n)\times\mathcal P(T_{n,d}).
\]
For a model $\M$, let
\[
t_{n,0}(\M,w)=c(w)
\]
and
\[
t_{n,d+1}(\M,w)
=
\bigl(c(w),\{t_{n,d}(\M,v):wRv\}\bigr).
\]

Every type is realized at the root of a finite rooted tree. For $c\subseteq P_n$, let
\[
\tau_c=
\bigwedge_{p\in c}p
\land
\bigwedge_{p\in P_n\setminus c}\neg p.
\]
For a type $(c,S)\in T_{n,d+1}$, let
\[
\tau_{(c,S)}
=
\tau_c
\land
\bigwedge_{s\in S}\Diamond\tau_s
\land
\Box\bigvee_{s\in S}\tau_s.
\]
By induction, $\tau_t$ holds precisely at points of type $t$, and the truth of every formula in $\mathcal L_{n,d}$ is determined by its depth-$d$ type.

Define
$e_d:T_{n,d}\to T_{0,d}$ recursively by
\[
e_0(c)=\varnothing
\]
and
\[
e_{d+1}(c,S)
=
\bigl(\varnothing,\{e_d(s):s\in S\}\bigr).
\]
Thus \(e_d\) forgets the colours of a depth-\(d\) type.

For a frame $\F=(W,R)$, let $U(\F)$ be the disjoint union of the tree unfoldings of $\F$ from all its points, with countably many copies of each successor at every step. More precisely, its points are finite sequences
\[
(w_0,(i_1,w_1),\ldots,(i_k,w_k)),
\]
where $i_j\in\omega$ and $w_{j-1}Rw_j$ for $1\leq j\leq k$. Its accessibility relation relates each sequence to its one-step extensions. The map $\pi:U(\F)\to\F$ sending each sequence to its last point is a surjective bounded morphism.

\begin{lemma}
\label{lem:variable-elimination}
For every modal formula $\varphi$, there is an effectively
constructible variable-free formula $\varphi^\circ$ of modal depth at most that of $\varphi$ such that, for every frame $\F$,
\[
\F\models\varphi^\circ
\quad\Longleftrightarrow\quad
U(\F)\models\varphi.
\]
\end{lemma}

\begin{proof}
We first show by induction on $d$ that, for every point $s$ of $U(\F)$ and every $t\in T_{n,d}$ satisfying
\[
e_d(t)=t_{0,d}(\F,\pi(s)),
\]
there is a valuation on the subtree rooted at $s$ under which $s$ has type $t$.

The case $d=0$ is immediate. Suppose $t=(c,S)\in T_{n,d+1}$. For each successor $v$ of $\pi(s)$, let
\[
S_v=\{u\in S:e_d(u)=t_{0,d}(\F,v)\}.
\]
By the assumption on $e_{d+1}(t)$, each $S_v$ is nonempty and
\[
\bigcup_{\pi(s)Rv}S_v=S.
\]
Since $S_v$ is finite, we may assign its members to the countably many successors of $s$ projecting to $v$ so that every member of $S_v$ is assigned at least once. By the induction hypothesis, each assigned type is realized by a valuation on the corresponding subtree. These subtrees are pairwise disjoint, so their valuations can be combined. Assigning colour $c$ to $s$ realizes $t$.

By renaming its variables, suppose $\varphi$ is over $P_n$ and has modal depth $d$. Let
\[
B_\varphi=\{t\in T_{n,d}:t\not\models\varphi\}
\]
and define
\[
\varphi^\circ
=
\neg\bigvee_{t\in B_\varphi}\tau_{e_d(t)}.
\]

If $\varphi$ fails at a point $s$ of $U(\F)$ under some valuation, its type $t$ belongs to $B_\varphi$. Since $\pi$ is a bounded morphism,
\[
e_d(t)=t_{0,d}(\F,\pi(s)).
\]
Thus $\tau_{e_d(t)}$ holds at $\pi(s)$, and $\varphi^\circ$ fails on $\F$.

Conversely, if $\varphi^\circ$ fails at $w\in W$, there is some $t\in B_\varphi$ such that
\[
e_d(t)=t_{0,d}(\F,w).
\]
By the preceding induction, a valuation on the subtree rooted at $(w)$ realizes $t$ there. Extend this valuation arbitrarily to the rest of $U(\F)$. Thus $U(\F)\not\models\varphi$.

\end{proof}

\begin{theorem}
\label{thm:variable-free}
\textbf{A modally definable class $\K$ is definable by variable-free formulas if and only if it reflects surjective bounded morphisms.} Moreover, under these equivalent conditions, if $\K$ has a defining formula of modal depth $d$, it has a variable-free defining formula of depth at most $d$.
\end{theorem}

\begin{proof}
Necessity follows from the invariance of variable-free validity under surjective bounded morphisms.

For sufficiency, let $\K=\Fr(\Sigma)$ and suppose $\K$ reflects surjective bounded morphisms. Since $\K$ is also closed under surjective bounded morphic images and $U(\F)\twoheadrightarrow\F$, we have
\[
\begin{aligned}
\F\in\K
&\quad\Longleftrightarrow\quad U(\F)\in\K\\
&\quad\Longleftrightarrow\quad U(\F)\models\Sigma\\
&\quad\Longleftrightarrow\quad
\F\models\{\varphi^\circ:\varphi\in\Sigma\},
\end{aligned}
\]
where the last equivalence follows from Lemma~\ref{lem:variable-elimination}. Hence $\K$ is definable by variable-free formulas. The claim about modal depth follows by applying the same construction to a single defining formula.
\end{proof}

\subsection{Constant modal logics}

Goldblatt \cite[Theorem~6.2]{Goldblatt2006} showed that a canonical normal modal logic invariant under bounded epimorphisms is constant, that is, axiomatizable over $\mathbf K$ by variable-free formulas. He asked whether Kripke completeness could replace canonicity. Theorem~\ref{thm:variable-free} gives an affirmative answer.

\begin{corollary}
\label{cor:constant-logics}
A normal modal logic $L$ is constant if and only if it is Kripke complete and $\Fr(L)$ reflects surjective bounded morphisms.
\end{corollary}

\begin{proof}
Constant logics are canonical and hence Kripke complete \cite[Lemma~5.1]{Goldblatt2006}. Reflection follows from the invariance of variable-free validity under surjective bounded morphisms.

Conversely, suppose $L$ is Kripke complete and $\Fr(L)$ reflects surjective bounded morphisms. By Theorem~\ref{thm:variable-free}, there is a set $\Gamma\subseteq\mathcal L_0$ such that
\[
\Fr(L)=\Fr(\Gamma).
\]
Let $L'=\mathbf K+\Gamma$. Then $L'$ is constant and hence Kripke complete. Since
\[
\Fr(L')=\Fr(\Gamma)=\Fr(L),
\]
Kripke completeness gives $L=L'$.
\end{proof}

Consequently, for normal modal logics whose frame classes are invariant under surjective bounded morphisms, Kripke completeness, canonicity, constant axiomatizability and determination by an elementary class are equivalent (cf.\ \cite[Corollary~6.3]{Goldblatt2006}).


\section{Relative definability on finite frames}
\label{sec:finite-relative}

We now consider relative definability on finite frames.
For the basic modal language, we restrict attention to transitive
frames, whereas no such restriction is needed for the language
with the universal modality.
For modal definability on finite frames, see
\cite{vanBenthem1989}.
We use characteristic formulas for finite frames,
with their points labelled by formulas in the
available variables.

For a finite frame $H=(I,Q)$ and formulas $t_i$ ($i\in I$), let
\[
\begin{split}
 B_H(t)={}&\left(\bigvee_i t_i\right)
 \wedge\bigwedge_{i\ne j}\neg(t_i\wedge t_j)\\
 &\wedge\bigwedge_{iQj}(t_i\to\Diamond t_j)
 \wedge\bigwedge_{\neg iQj}(t_i\to\neg\Diamond t_j),\\
 \Delta_H(t)={}&\U B_H(t)\wedge\bigwedge_i\E t_i.
\end{split}
\]

If $\Delta_H(t)$ holds in a model, the map sending each point
to the unique $i\in I$ such that $t_i$ is true at that point
is a surjective bounded morphism onto $H$.
The first two conjuncts of $B_H(t)$ ensure that the map is
well-defined, the remaining conjuncts give the back and forth
conditions, and the conjuncts $\E t_i$ ensure surjectivity.

If $H$ is generated by $a$, let
\[
 \theta_{H,a}(t)=t_a\wedge B_H(t)\wedge\Box B_H(t).
\]
If $\theta_{H,a}(t)$ holds at a point $w$ of a model on a
transitive frame, the same map is a surjective bounded morphism
from the subframe generated by $w$ onto $H$.
Indeed, by transitivity, every point of this subframe is either
$w$ or a successor of $w$. Surjectivity follows from the back
condition and the fact that $H$ is generated by $a$.

\subsection{Finite frames with the universal modality}

\begin{theorem}\label{thm:finite-global}
Let $\mathcal D$ be a class of finite frames closed under
surjective bounded morphic images, and let $\K\subseteq\mathcal D$.
Then $\K$ is definable relative to $\mathcal D$ by a theory
in the universal language with at most $n$ variables per formula
if and only if it is closed under surjective bounded morphic
images and reflects $n$-localizations within $\mathcal D$.
\end{theorem}

\begin{proof}
Necessity follows from validity preservation and the localization
argument, since finite localizations are surjective bounded
morphic images of the original frames and hence belong to
$\mathcal D$.

For sufficiency, suppose $\F\in\mathcal D$ validates all
$n$-variable formulas in the universal language valid on $\K$.
Let $S=\{X_1,\ldots,X_j\}$, where $j\leq n$, and let $H=\F_S$.
Each atom of $\A_S$ is represented by a term in the generators,
and hence by a formula $t_i$ in $p_1,\ldots,p_j$.
Under the valuation $V(p_i)=X_i$, the model on $\F$ satisfies
$\Delta_H(t)$ by Lemma~\ref{lem:finite-atoms}.

Suppose $H\notin\K$. By closure under surjective bounded
morphic images, no model on a frame in $\K$ satisfies
$\Delta_H(t)$. Thus $\neg\Delta_H(t)$ is an $n$-variable
formula valid on $\K$ but not on $\F$, a contradiction.
Hence $\F_S\in\K$ for every $S$ with $|S|\leq n$.
By reflection of $n$-localizations, $\F\in\K$.
\end{proof}

In the unrestricted universal language, closure under surjective
bounded morphic images alone characterizes relative definability
on finite frames \cite[Theorem~20]{vanBenthemTenCateYang2026}.
of variables is fixed.

\subsection{Finite transitive frames}

\begin{theorem}\label{thm:finite-ordinary}
Let $\mathcal D$ be the class of finite transitive frames
(or finite reflexive transitive frames), and let
$\K\subseteq\mathcal D$.
Then $\K$ is $\Ln$-definable relative to $\mathcal D$
if and only if it is closed under generated subframes,
finite nonempty disjoint unions and surjective bounded
morphic images, and reflects $n$-localizations within
$\mathcal D$.
\end{theorem}

\begin{proof}
Necessity is as before.

For sufficiency, suppose $\F\in\mathcal D$ validates
$\Th_n(\K)$. Let $S=\{X_1,\ldots,X_j\}$, where $j\leq n$,
and let $H=\F_S$.

Suppose $H\notin\K$. Then some subframe $H_a$ generated
by a point $a$ of $H$ does not belong to $\K$.
Otherwise, the disjoint union of all these generated subframes
would belong to $\K$ and admit a surjective bounded morphism
onto $H$.

For each point $i$ of $H_a$, let $t_i$ be a formula in
$p_1,\ldots,p_j$ representing the corresponding atom of
$\A_S$. Under the valuation $V(p_i)=X_i$,
$\theta_{H_a,a}(t)$ holds at every point of $\F$ belonging
to the atom $a$, since $q_S$ restricts to a surjective bounded
morphism between the corresponding generated subframes.

However, $\theta_{H_a,a}(t)$ cannot hold at any point of a
model on a frame in $\K$, since the subframe generated by
that point would admit a surjective bounded morphism onto
$H_a$. By closure under generated subframes and surjective
bounded morphic images, this would imply $H_a\in\K$.

Thus $\neg\theta_{H_a,a}(t)$ belongs to $\Th_n(\K)$ but is
not valid on $\F$, a contradiction.
Hence $\F_S\in\K$ for every $S$ with $|S|\leq n$.
By reflection of $n$-localizations, $\F\in\K$.
\end{proof}

For $n=0$, closure under surjective bounded morphic images
and reflection of $0$-localizations can be replaced by
invariance under surjective bounded morphisms within
$\mathcal D$.
Indeed, $\F_\varnothing$ is a surjective bounded morphic
image of every finite frame $\F$, and variable-free validity
is invariant under surjective bounded morphisms.

\section{Definability by theories and single formulas}
\label{sec:theory-formula}

\subsection{Two notions of variable rank}

For $\K\subseteq\mathcal D$, let $\rk_{\mathcal D}(\K)$
be the least $n$ for which $\K$ is $\Ln$-definable relative
to $\mathcal D$, and let $\rk^{\mathrm{f}}_{\mathcal D}(\K)$
be the least $n$ for which $\K$ is definable relative to
$\mathcal D$ by a single formula in $\Ln$.
In each case, the value is $\infty$ if no such $n$ exists.
We omit the subscript when $\mathcal D$ is the class of all
frames, and use the superscript $\mathsf U$ for the corresponding
ranks in the universal language.

\begin{proposition}\label{prop:finite-definitions}
For any class $\K\subseteq\mathcal D$, the following are equivalent:
\begin{enumerate}
\item $\K$ is definable relative to $\mathcal D$ by finitely
many formulas in $\Ln$;
\item $\K$ is definable relative to $\mathcal D$ by a single
formula in $\Ln$.
\end{enumerate}
\end{proposition}

\begin{proof}
The implication from (2) to (1) is immediate.
For the converse, rename the variables of each formula into
$P_n$ and take their conjunction.
Injective renaming preserves frame validity.
\end{proof}

For a fixed depth $d$, there are only finitely many logical
equivalence classes of formulas over $P_n$ of modal depth
at most $d$, by the finite-depth types of
Section~\ref{sec:variable-free}.
Hence any defining theory with a uniform bound on both the
number of variables and the modal depth can be replaced by
a single formula with the same bounds.
This observation holds in the universal language as well:
at each depth the types record, in addition, the set of types
of the preceding depth realized anywhere in the model.

Without a uniform bound on modal depth, however, definability
by an $n$-variable theory need not imply definability by a
single formula, even if arbitrarily many variables are allowed.

A point has height $h$ if $h$ is the greatest length of an
$R$-path starting at that point.
Here paths may repeat points.
A point has infinite height if there is no finite bound on
the lengths of such paths.
For $h\geq 0$, let
\[
 \chi_h=\Box^{h+1}\bot\wedge\neg\Box^h\bot,
 \qquad \Box^0\bot=\bot.
\]
Thus $\chi_h$ holds at a point if and only if it has height $h$.

For example, for $k\geq 1$, the class of frames in which each
point has at most $k$ successors of any given finite height
has variable rank $\qceil{\log_2(k+1)}$, but is not definable
by a single formula.
The upper bound is obtained by using $k+1$ distinct colour
formulas to distinguish successors satisfying $\chi_h$, for
each $h\geq 0$.
The lower bound follows from the branching construction in
Section~\ref{sec:compression}, and non-definability by a single
formula follows by extending branches of finite rooted trees
beyond the modal depth of the formula.

\subsection{Preservation under adding a reflexive edge}

We use the following lemma to establish two further differences
between definability by theories and by single formulas.
In what follows, modal depth counts occurrences of the
universal modality as well as those of $\Diamond$ and $\Box$.

\begin{lemma}\label{lem:reflexive-edge}
Let $\F=(W,R)$ be transitive and let $(\F,V)$ be a model over
$P_n$.
Suppose that $xRy$ and that $x$ and $y$ have the same ordinary
depth-$d$ type.
Adding the reflexive edge $(x,x)$ preserves, at every point
under $V$, the truth of all formulas over $P_n$ of modal depth
at most $d$, including formulas in the universal language.
The resulting frame is transitive.
\end{lemma}

\begin{proof}
Adding a reflexive edge preserves transitivity.
Let $M=(\F,V)$ and let $M'$ be the resulting model.

Within $M$, points of the same ordinary depth-$j$ type agree
on all formulas in the universal language of modal depth
at most $j$.
This follows by induction, since the truth of a formula
of the form $\U\psi$ is the same at every point of a model.

We now show by induction on formulas that $M$ and $M'$
agree at every point on all formulas of modal depth at most $d$.
The atomic and Boolean cases are immediate.
The case of the universal modality follows from the induction
hypothesis at every point.

For $\Diamond\psi$, the only possible new successor is $x$
itself at $x$.
If $\psi$ holds at $x$ in $M'$, then it holds there in $M$
by the induction hypothesis.
Since $x$ and $y$ have the same ordinary depth-$d$ type
in $M$, $\psi$ also holds at $y$ in $M$.
Thus $x$ already has a successor satisfying $\psi$ in $M$.
The truth of $\psi$ at each of the original successors is
preserved by the induction hypothesis.
Hence $\Diamond\psi$ has the same truth value at every point
in $M$ and $M'$.
\end{proof}

In particular, under any valuation of $P_n$, a strict
transitive chain with more than $|T_{n,d}|$ points contains
two distinct points $x$ and $y$ of the same ordinary
depth-$d$ type, with $xRy$.
By Lemma~\ref{lem:reflexive-edge}, adding the reflexive edge
$(x,x)$ preserves the truth of all formulas over $P_n$
of modal depth at most $d$.
The choice of $x$ may depend on the valuation.

\subsection{A counterexample to a finite definability conjecture}

Let $\mathcal T_{\mathrm{fin}}$ be the class of finite transitive
frames, and let $\mathcal R$ be its subclass consisting of
frames with at least one reflexive point.

\begin{theorem}\label{thm:finite-reflexive-separation}
Relative to $\mathcal T_{\mathrm{fin}}$, $\mathcal R$ is
definable by a variable-free theory in the universal language
but not by any single formula of that language.
Moreover, relative to the class of all finite frames,
$\mathcal R$ is definable by a single first-order sentence
and by a theory in the universal language, but not by a
single formula in that language.
\end{theorem}

\begin{proof}
In a finite transitive frame, paths of arbitrarily large
finite length exist if and only if there is a reflexive point.
Indeed, a sufficiently long path must repeat a point,
and transitivity implies that this point is reflexive.
Conversely, a reflexive point gives paths of arbitrary
finite length.

Thus the variable-free theory
\[
 \{\E\Diamond^j\top:j\geq 1\}
\]
defines $\mathcal R$ relative to $\mathcal T_{\mathrm{fin}}$.
Adding the transitivity axiom $\Box p\to\Box\Box p$ gives
a definition relative to all finite frames.
The first-order definition is
\[
 \forall x\forall y\forall z
 ((Rxy\wedge Ryz)\to Rxz)
 \wedge \exists x\,Rxx.
\]

Suppose that a formula $\varphi$ over $P_n$ of modal depth
$d$ defines $\mathcal R$ relative to $\mathcal T_{\mathrm{fin}}$.
Let $\F$ be a strict transitive chain with more than
$|T_{n,d}|$ points.
Since $\F\notin\mathcal R$, there is a valuation $V$ and a
point $w$ at which $\varphi$ is false.
Under $V$, there are distinct points $x$ and $y$ of the same
ordinary depth-$d$ type with $xRy$.
By Lemma~\ref{lem:reflexive-edge}, adding the reflexive edge
$(x,x)$ preserves the falsity of $\varphi$ at $w$.
However, the resulting finite transitive frame belongs to
$\mathcal R$, a contradiction.

Non-definability by a single formula relative to all finite
frames follows as well.
\end{proof}

In particular,
\[
 \rk^{\mathsf U}_{\mathcal T_{\mathrm{fin}}}(\mathcal R)=0,
 \qquad
 \rk^{\mathsf U,\mathrm{f}}_{\mathcal T_{\mathrm{fin}}}
 (\mathcal R)=\infty.
\]

Van Benthem, ten Cate and Yang
\cite[Section~5.1]{vanBenthemTenCateYang2026}
conjecture that a class of finite frames definable by a theory
in the universal language and by a single first-order sentence
is definable by a single formula in the universal language.
Theorem~\ref{thm:finite-reflexive-separation} gives a
counterexample.

\subsection{A finite gap between the two ranks}

In a transitive frame, a point of finite height $h$ has
successors of every height $0,\ldots,h-1$, and no successor
of height at least $h$.

\begin{corollary}\label{cor:irreflexive-gap}
Let $\mathcal I$ be the class of finite irreflexive transitive
frames.
In the basic modal language,
\[
 \rk_{\mathcal T_{\mathrm{fin}}}(\mathcal I)=0,
 \qquad
 \rk^{\mathrm{f}}_{\mathcal T_{\mathrm{fin}}}(\mathcal I)=1.
\]
\end{corollary}

\begin{proof}
The variable-free theory
\[
 \{\Diamond^j\top\to\Diamond\chi_{j-1}:j\geq 1\}
\]
defines $\mathcal I$ relative to $\mathcal T_{\mathrm{fin}}$.
Indeed, in a finite irreflexive transitive frame, every point
has finite height.
If $\Diamond^j\top$ holds at a point, its height is at least
$j$, and hence it has a successor of height $j-1$.
Conversely, if a finite transitive frame has a reflexive
point, the antecedent holds there for every $j$, whereas
for $j>|W|$ no point has height $j-1$.

The L\"ob formula
\[
 \Box(\Box p\to p)\to\Box p
\]
defines $\mathcal I$ relative to $\mathcal T_{\mathrm{fin}}$.
To see this, suppose that $\Box p$ is false at a point $w$
of a finite irreflexive transitive frame.
Among the successors of $w$ at which $p$ is false,
choose one that has no successor at which $p$ is false.
Such a point exists by finiteness and transitivity.
It satisfies $\Box p$ but not $p$, so
$\Box(\Box p\to p)$ is false at $w$.

Conversely, if $x$ is reflexive, let $V(p)=W\setminus\{x\}$.
Every successor of $x$ satisfies $\Box p\to p$, including
$x$ itself, but $\Box p$ is false at $x$.
Thus the L\"ob formula is not valid on the frame.

Suppose that a variable-free formula $\varphi$
of modal depth $d$ defines $\mathcal I$ relative to
$\mathcal T_{\mathrm{fin}}$.
Then $\varphi$ is valid on a strict transitive chain with
more than $|T_{0,d}|$ points.
By Lemma~\ref{lem:reflexive-edge}, adding a suitable reflexive
edge preserves its validity, since $\varphi$ contains no
propositional variables.
The resulting frame does not belong to $\mathcal I$,
a contradiction.
\end{proof}

\section{Exact variable bounds}\label{sec:compression}

\subsection{Lower bounds via bounded morphisms}

For each colour $c\subseteq P_n$, let
\[
 C_c=\bigwedge_{p\in c}p
     \wedge\bigwedge_{p\in P_n\setminus c}\neg p.
\]
We call these $2^n$ formulas colour formulas.
For $n=0$, the only colour formula is $\top$.

A bounded morphism $f:\F\to\G$ preserves a valuation $V$
on $\F$ if there is a valuation $V'$ on $\G$ such that
$V(p)=f^{-1}[V'(p)]$ for every variable $p$ under consideration.

\begin{lemma}\label{lem:compress}
Suppose $\F\in\mathcal D\setminus\K$ and, for every valuation
of $P_n$ on $\F$, there is a surjective bounded morphism
onto a frame in $\K$ preserving the valuation.
Then $\rk_{\mathcal D}(\K)>n$.
\end{lemma}

\begin{proof}
Let $V$ be a valuation of $P_n$ on $\F$, and let
$f:\F\to\G$ be a surjective bounded morphism as above.
Since $\G\in\K$, every formula in $\Th_n(\K)$ is true at
every point of $\G$ under the induced valuation.
By the bounded morphism lemma, every such formula is true
at every point of $\F$ under $V$.
Since $V$ was arbitrary, $\F\models\Th_n(\K)$.
As $\F\notin\K$, no $\Ln$-theory defines $\K$ relative
to $\mathcal D$.
\end{proof}

The same argument applies to the universal language, since
the bounded morphisms are surjective.

For finite frames, the converse also holds if $\K$ is
already modally definable relative to $\mathcal D$.

\begin{proposition}
\label{prop:finite-quotient}\label{prop:finite-witness}
Let $\mathcal D$ be closed under surjective bounded morphic
images, let $\K\subseteq\mathcal D$ be defined relative to
$\mathcal D$ by a modal theory $\Sigma$, and let
$\F=(W,R)\in\mathcal D$ be finite.
The following are equivalent:
\begin{enumerate}[label=(\roman*)]
\item $\F\models\Th_n(\K)$;
\item $\F_S\in\K$ for every $S\subseteq\Pow(W)$
      with $|S|\leq n$;
\item for every valuation of $P_n$ on $\F$, there is a
      surjective bounded morphism onto a frame in $\K$
      preserving the valuation.
\end{enumerate}
\end{proposition}

\begin{proof}
(i) implies (ii).
Let $S=\{X_1,\ldots,X_j\}$, where $j\leq n$,
and let $H=\F_S$.
Since $H$ is a surjective bounded morphic image of $\F$,
it belongs to $\mathcal D$.

Suppose $H\notin\K$.
Then some $\sigma\in\Sigma$ is false at a point of $H$
under some valuation $V$.
For each variable $p$ occurring in $\sigma$,
$q_S^{-1}[V(p)]$ is a union of atoms of $\A_S$ and hence
is the truth set of some formula $\psi_p$ in
$p_1,\ldots,p_j$ under the valuation $V_S(p_i)=X_i$.
Substituting $\psi_p$ simultaneously for each variable $p$
in $\sigma$ gives a formula with at most $n$ variables
which is valid on $\K$ but false at a point of $\F$
under $V_S$, by the bounded morphism lemma.
This contradicts (i).

(ii) implies (iii).
Given a valuation $V$ of $P_n$ on $\F$, let
$S=\{V(p):p\in P_n\}$.
Then $q_S:\F\to\F_S$ is a surjective bounded morphism
preserving the valuation, and $\F_S\in\K$ by (ii).

(iii) implies (i) by the bounded morphism lemma.
\end{proof}

\subsection{Bounded branching}

\begin{theorem}\label{thm:degree}
For $k\geq 0$, let $\K_k$ be the class of frames in which
each point has at most $k$ successors. Then
\[
 \rk(\K_k)=\rk^{\mathrm f}(\K_k)
 =\qceil{\log_2(k+1)}.
\]
The same bounds hold relative to finite frames and to
finite rooted trees.
\end{theorem}

\begin{proof}
Let $m=\qceil{\log_2(k+1)}$ and choose $k+1$ distinct
colour formulas $C_1,\ldots,C_{k+1}$ in $m$ variables.
The formula
\[
 \neg\bigwedge_{i=1}^{k+1}\Diamond C_i
\]
defines $\K_k$.
Indeed, if a point has at least $k+1$ successors, there
is a valuation assigning distinct colours to $k+1$ of
them. Conversely, since the $C_i$ are pairwise inconsistent,
a point satisfying every $\Diamond C_i$ has at least
$k+1$ distinct successors.

For the lower bound, suppose $2^n\leq k$.
Let $\F$ be a star with root $r$ and $k+1$ leaves,
which we call a \emph{Star-Color (Hoshiiro) frame}.
Under any valuation of $P_n$, the leaves are partitioned
into at most $2^n$ nonempty sets according to their colours.
Keep the root separate and identify leaves of the same colour.
The resulting map is a surjective bounded morphism onto
a star with at most $k$ leaves and preserves the valuation.
By Lemma~\ref{lem:compress}, $\rk(\K_k)>n$.
Since both frames are finite rooted trees, the same lower
bound holds relative to finite frames and to finite rooted
trees.
\end{proof}

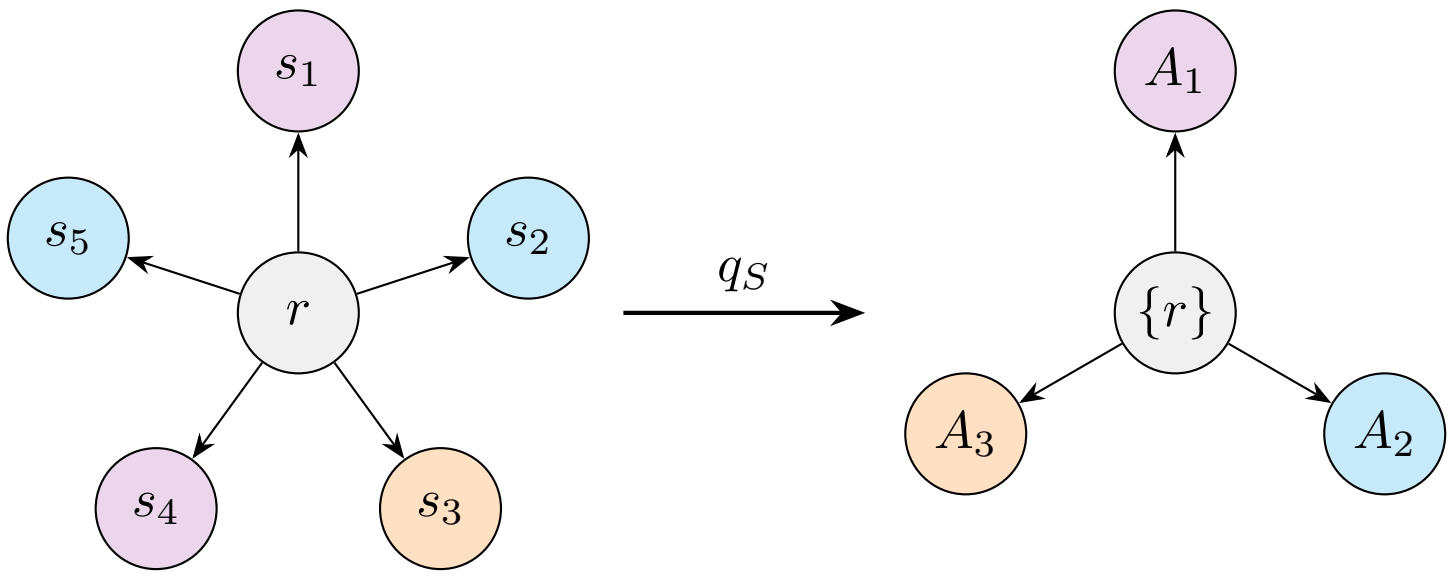
\begin{figure}[ht]
\centering
\begin{tikzpicture}[>=Stealth, every node/.style={font=\small},
 leaf/.style={circle,draw,minimum size=8mm,inner sep=1pt},
 root/.style={circle,draw,minimum size=8mm,inner sep=1pt,fill=gray!12}]
 \node[root] (r) at (0,0) {$r$};
 \node[leaf,fill=violet!16] (s1) at (90:1.6) {$s_1$};
 \node[leaf,fill=cyan!20] (s2) at (18:1.6) {$s_2$};
 \node[leaf,fill=orange!24] (s3) at (-54:1.6) {$s_3$};
 \node[leaf,fill=violet!16] (s4) at (-126:1.6) {$s_4$};
 \node[leaf,fill=cyan!20] (s5) at (162:1.6) {$s_5$};
 \foreach \x in {s1,s2,s3,s4,s5} \draw[->] (r)--(\x);
 \draw[->,thick] (2.15,0)--node[above] {$q_S$} (3.75,0);
 \begin{scope}[xshift=5.8cm]
 \node[root] (rr) at (0,0) {$\{r\}$};
 \node[leaf,fill=violet!16] (a1) at (90:1.6) {$A_1$};
 \node[leaf,fill=cyan!20] (a2) at (-30:1.6) {$A_2$};
 \node[leaf,fill=orange!24] (a3) at (210:1.6) {$A_3$};
 \foreach \x in {a1,a2,a3} \draw[->] (rr)--(\x);
 \end{scope}
\end{tikzpicture}
\caption{A Star-Color (Hoshiiro) frame
and its localization with three leaves.
}
\label{fig:star}
\end{figure}

The localization of a Star-Color (Hoshiiro) frame can also
be obtained directly from its complex algebra.
Let $L$ be a nonempty set of leaves and let
$S=\{X_1,\ldots,X_j\}$.
For each $I\subseteq\{1,\ldots,j\}$, let
\[
 A_I=L\cap\bigcap_{i\in I}X_i
       \cap\bigcap_{i\notin I}(W\setminus X_i).
\]
Since $d_R W=\{r\}$, the singleton $\{r\}$ belongs to
$\A_S$, and so does each $A_I$.
Conversely, the Boolean algebra whose atoms are $\{r\}$
and the nonempty $A_I$ contains every generator $X_i$
and is closed under $d_R$, since every value of $d_R$
is either $\{r\}$ or $\varnothing$.
Thus this algebra is precisely $\A_S$.
The corresponding localization is the star obtained by
identifying leaves of the same colour, as illustrated in
Figure~\ref{fig:star}.
This also holds when $L$ is infinite.

The same argument gives the bound
$\qceil{\log_2(k+1)}$ for the class of frames in which
each point has at most $k$ dead-end successors.
A defining formula is
\[
 \neg\bigwedge_{i=1}^{k+1}
 \Diamond(C_i\wedge\Box\bot).
\]

Relative to equivalence frames, the class of frames whose
equivalence classes have at most $k$ points ($k\geq 1$)
also has rank $\qceil{\log_2(k+1)}$.
The lower bound follows by identifying points of the same
colour in the complete reflexive $(k+1)$-point frame.

In particular, for every $n\geq 0$, the degree bound
$2^{n+1}-1$ is definable by a formula of modal depth one
in $n+1$ variables but not by an $n$-variable theory,
even relative to finite rooted trees.

\subsection{Bounds on cluster size}

On a reflexive transitive frame, a cluster is an equivalence
class under mutual accessibility.
Unlike bounded branching, definability of a bound on cluster
size depends on the class of frames under consideration.

\begin{theorem}\label{thm:fatness}
Relative to finite reflexive transitive frames, the class of
frames whose clusters have at most $k$ points ($k\geq 1$)
has variable rank $\qceil{\log_2(k+1)}$.
\end{theorem}

\begin{proof}
Let $\mathcal D$ be the class of finite reflexive transitive
frames and let $\K$ be the subclass whose clusters have at
most $k$ points.

Clearly, $\K$ is closed under generated subframes and finite
disjoint unions.

To show closure under surjective bounded morphic images,
let $f:\F\to\G$ be a surjective bounded morphism with
$\F\in\K$, and let $C$ be a cluster of $\G$.
Choose a maximal cluster $B$ of $\F$ among those whose
images are contained in $C$.
Such a cluster exists since $\F$ is finite and $f$ is
surjective.

Let $x\in B$ and $c\in C$.
Since $f(x)Rc$, the back condition gives a point $y$
such that $xRy$ and $f(y)=c$.
By maximality of $B$, we have $y\in B$.
Thus $f[B]=C$, and hence $|C|\leq |B|\leq k$.

Let $n=\qceil{\log_2(k+1)}$.
Suppose $\F\in\mathcal D\setminus\K$.
Assign distinct colours in $n$ variables to $k+1$ points
of a cluster of $\F$.
Let $S$ be the set of values of these variables.
The corresponding localization $\F_S$ keeps these points
distinct and mutually accessible.
Thus $\F_S\notin\K$.
Hence $\K$ reflects $n$-localizations within $\mathcal D$.
By Theorem~\ref{thm:finite-ordinary}, $\K$ is
$\Ln$-definable relative to $\mathcal D$.

For the lower bound, suppose $2^m\leq k$.
Consider the complete reflexive $(k+1)$-point frame.
Under any valuation of $P_m$, identifying points of the
same colour gives a surjective bounded morphism onto
a complete reflexive frame with at most $k$ points,
preserving the valuation.
By Lemma~\ref{lem:compress}, $\rk_{\mathcal D}(\K)>m$.
\end{proof}

Finiteness is essential for closure under surjective bounded
morphic images.
The frame $(\mathbb N,\leq)$ has only singleton clusters,
but the map sending each natural number to its residue
modulo $k+1$ is a surjective bounded morphism onto the
complete reflexive $(k+1)$-point frame.
Thus the bound on cluster size is not definable relative
to all reflexive transitive frames, even by a theory in
the universal language.

\subsection{Height-dependent degree bounds}
\label{sec:height-bounds}

The preceding branching argument uses propositional variables
to distinguish successors.
If some successors can already be distinguished by variable-free
formulas, fewer variables may suffice.

Recall that $\mathcal T_{\mathrm{fin}}$ is the class of finite
transitive frames and that $\chi_h$ defines height $h$
(Section~\ref{sec:theory-formula}).
Given a sequence of integers $(b_h)_{h\geq 1}$ with $b_h\geq h$,
let $\K_b$ be the class of finite transitive frames in which
each point of finite positive height $h$ has at most $b_h$
successors.

\begin{theorem}\label{thm:height-degree-rank}
The class $\K_b$ is modally definable relative to
$\mathcal T_{\mathrm{fin}}$, and
\begin{equation}\label{eq:height-degree-rank}
 \rk_{\mathcal T_{\mathrm{fin}}}(\K_b)
 =
 \rk^{\mathsf U}_{\mathcal T_{\mathrm{fin}}}(\K_b)
 =
 \sup_{h\geq 1}\qceil{\log_2(b_h-h+2)}.
\end{equation}
\end{theorem}

\begin{proof}
For the upper bound, let $h\geq 1$ and
$m=\qceil{\log_2(b_h-h+2)}$.
For each tuple of positive integers
$(s_0,\ldots,s_{h-1})$ satisfying
\[
 \sum_{i=0}^{h-1}s_i=b_h+1,
\]
consider the formula
\[
 \chi_h\to
 \neg\bigwedge_{i=0}^{h-1}
     \bigwedge_{j=1}^{s_i}
     \Diamond(\chi_i\wedge C_j),
\]
where $C_1,\ldots,C_{b_h-h+2}$ are distinct colour
formulas in $m$ variables.
There are sufficiently many colour formulas, since
$2^m\geq b_h-h+2$ and
\[
 s_i\leq b_h+1-(h-1)=b_h-h+2.
\]

The conjunction negated in the consequent can hold only if
the point has at least $b_h+1$ distinct successors:
the formulas $\chi_i$ distinguish successors of different
heights, and the colour formulas distinguish successors
of the same height.

Conversely, suppose a point of height $h$ has more than
$b_h$ successors.
By transitivity, it has successors of every height
$0,\ldots,h-1$.
Choose $b_h+1$ distinct successors, including at least
one of each height.
Let $s_i$ be the number of chosen successors of height $i$.
Assign distinct colours $C_1,\ldots,C_{s_i}$ to the
chosen successors of height $i$.
Under this valuation, the corresponding formula is false
at the original point.

Taking these formulas for every $h\geq 1$ gives a definition
of $\K_b$ relative to $\mathcal T_{\mathrm{fin}}$ and
establishes the upper bound.

For the lower bound, let $h\geq 1$ and suppose
$2^n<b_h-h+2$.
Take a strict transitive chain with one point of each
height $0,\ldots,h-2$.
Add $b_h-h+2$ mutually incomparable points, each having
every point of the chain as a successor.
Finally, add a root having every other point as a successor.
For $h=1$, the lower chain is empty.

The root has height $h$ and
\[
 (h-1)+(b_h-h+2)=b_h+1
\]
successors.
Every other point has as many successors as its height.
Since $b_i\geq i$ for every $i\geq 1$, the bound is
violated only at the root.

Under any valuation of $P_n$, two of the $b_h-h+2$
points of height $h-1$ have the same colour.
Identify these two points.
Since they have identical successor sets, the resulting
map is a surjective bounded morphism preserving the valuation.

The resulting frame is finite and transitive.
The root still has height $h$, but now has exactly $b_h$
successors.
All other points still have as many successors as their
height.
Thus the resulting frame belongs to $\K_b$.

By Lemma~\ref{lem:compress},
$\rk_{\mathcal T_{\mathrm{fin}}}(\K_b)>n$.
Since this holds for every $h\geq 1$ and every $n$ with
$2^n<b_h-h+2$, the required lower bound follows.

The same bounds hold in the universal language, since
the defining formulas belong to the basic modal language
and the bounded morphisms used in the lower-bound proof
are surjective.
\end{proof}

\begin{corollary}\label{cor:height-no-single}
For every sequence of integers $(b_h)_{h\geq 1}$ with
$b_h\geq h$,
\[
 \rk^{\mathrm f}_{\mathcal T_{\mathrm{fin}}}(\K_b)
 =
 \rk^{\mathsf U,\mathrm f}_{\mathcal T_{\mathrm{fin}}}(\K_b)
 =\infty.
\]
In particular, for every $n\geq 1$, there is a class of
finite transitive frames of variable rank $n$ in both
languages which is not definable by any single formula,
even in the universal language.
\end{corollary}

\begin{proof}
Suppose that a formula $\varphi$ in the universal language
over $P_m$ of modal depth $d$ defines $\K_b$ relative to
$\mathcal T_{\mathrm{fin}}$.

Choose $h$ such that $h-1>|T_{m,d}|$, and let $\F$ be
the frame constructed in the lower-bound proof of
Theorem~\ref{thm:height-degree-rank}.
Its root has height $h$ and $b_h+1$ successors, whereas
every other point has as many successors as its height.

Since $\F\notin\K_b$, there is a valuation $V$ and a point
at which $\varphi$ is false.
The lower chain contains $h-1$ points, so there are two
distinct points $x$ and $y$ in the chain with $xRy$ and
the same ordinary depth-$d$ type under $V$.
By Lemma~\ref{lem:reflexive-edge}, adding the reflexive
edge $(x,x)$ preserves the truth of $\varphi$ at every
point under $V$.

In the resulting frame, $x$ and every point having $x$
as a successor have infinite height.
Every remaining point belongs to the unchanged part of
the lower chain and has as many successors as its height.
Thus the resulting frame belongs to $\K_b$, but
$\varphi$ is not valid on it, a contradiction.

Since the basic modal language is a fragment of the
universal language, non-definability by a single formula
in the latter implies non-definability by a single formula
in the former.

For the last assertion, let
\[
 b_h=h+2^{n-1}-1
 \qquad (h\geq 1).
\]
Then
\[
 \qceil{\log_2(b_h-h+2)}
 =
 \qceil{\log_2(2^{n-1}+1)}
 =n.
\]
Theorem~\ref{thm:height-degree-rank} gives the required
variable rank in both languages.
\end{proof}

\subsection{Common successors, density and width}

For $k\geq 2$, let $\mathcal C_k$ be the class of frames
satisfying
\begin{equation}\label{eq:CR}
 \forall x\forall y_1\cdots y_k
 \left(
 \bigwedge_{i=1}^k xRy_i
 \to
 \exists z\bigwedge_{i=1}^k y_iRz
 \right).
\end{equation}
For $k\geq 1$, let $\mathcal D_k$ be the class of frames
satisfying
\begin{equation}\label{eq:density}
 \forall x\forall y_1\cdots y_k
 \left(
 \bigwedge_{i=1}^k xRy_i
 \to
 \exists z\left(xRz\wedge\bigwedge_{i=1}^k zRy_i\right)
 \right),
\end{equation}
and let $\mathcal W_k$ be the class of frames satisfying
\begin{equation}\label{eq:width}
 \forall x\forall y_1\cdots y_{k+1}
 \left(
 \bigwedge_{i=1}^{k+1}xRy_i
 \to
 \bigvee_{i<j}(y_i=y_j\vee y_iRy_j\vee y_jRy_i)
 \right).
\end{equation}
These are confluence, density and width conditions,
respectively. The points in the tuples need not be distinct.

We recover the variable bounds of Vakarelov
\cite{Vakarelov2003} and Iliev \cite{Iliev2025}
using surjective bounded morphisms preserving valuations.

\begin{lemma}\label{lem:three-upper}
The following formulas define $\mathcal C_k$,
$\mathcal D_k$ and $\mathcal W_k$, respectively.
\begin{enumerate}
\item For $\mathcal C_k$, let $m=\qceil{\log_2 k}$,
choose $k$ distinct colour formulas $C_1,\ldots,C_k$
in $m$ variables, and let $D_i=\neg C_i$. Then
\begin{equation}\label{eq:confluence-code}
 \gamma_k=
 \left(\bigwedge_{i=1}^{k-1}\Diamond\Box D_i\right)
 \to
 \Box\Diamond\bigwedge_{i=1}^{k-1}D_i.
\end{equation}

\item For $\mathcal D_k$, let $m=\qceil{\log_2(k+1)}$
and choose $k+1$ distinct colour formulas
$C_1,\ldots,C_{k+1}$ in $m$ variables. Then
\begin{equation}\label{eq:density-code}
 \delta_k=
 \bigwedge_{j=1}^k
 \left(
 \bigwedge_{i=1}^j\Diamond C_i
 \to
 \Diamond\bigwedge_{i=1}^j\Diamond C_i
 \right).
\end{equation}

\item For $\mathcal W_k$, let $m=\qceil{\log_2(k+2)}$
and choose $k+2$ distinct colour formulas
$C_1,\ldots,C_{k+2}$ in $m$ variables. Then
\begin{equation}\label{eq:width-code}
 \omega_k=
 \neg\bigwedge_{i=1}^{k+1}
 \Diamond\left(
 C_i\wedge\Box\bigwedge_{\substack{1\leq j\leq k+1\\j\ne i}}
 \neg C_j
 \right).
\end{equation}
\end{enumerate}
\end{lemma}

\begin{proof}
Validity of the formulas on the corresponding frame
classes follows directly from the respective frame
conditions.

For the converse, suppose that $y_1,\ldots,y_k$ are
successors of $x$ with no common successor.
Assign to each point $z$ the colour specified by $C_i$,
where $i$ is the least index such that $y_iRz$ does
not hold. Then each $y_i$ satisfies $\Box D_i$ for
$i<k$, but no successor of $y_k$ satisfies all the
$D_i$ with $i<k$. Thus $\gamma_k$ is false at $x$.

For density, let $y_1,\ldots,y_j$ be the distinct points
in a tuple violating \eqref{eq:density} at $x$.
Assign the colour specified by $C_i$ only to $y_i$
for each $i\leq j$, and the colour specified by
$C_{k+1}$ to all other points. The $j$th conjunct
of $\delta_k$ is then false at $x$.

For width, assign distinct colours specified by
$C_1,\ldots,C_{k+1}$ to $k+1$ distinct, pairwise
incomparable successors of $x$, and the colour
specified by $C_{k+2}$ to all other points.
Then $\omega_k$ is false at $x$.
\end{proof}

\begin{theorem}\label{thm:three-ranks}
For each of the following classes, the four ranks
$\rk$, $\rk^{\mathrm f}$, $\rk^{\mathsf U}$ and
$\rk^{\mathsf U,\mathrm f}$ coincide and have the
following values:
\[
\begin{array}{c|c|c}
 \text{Class}&\text{Range}&\text{Rank}\\\hline
 \mathcal C_k&k\geq 2&\qceil{\log_2 k}\\
 \mathcal D_k&k\geq 1&\qceil{\log_2(k+1)}\\
 \mathcal W_k&k\geq 1&\qceil{\log_2(k+2)}
\end{array}
\]
The same ranks hold relative to finite frames.
For $\mathcal W_k$, they also hold relative to finite
reflexive transitive frames and to all reflexive
transitive frames.
\end{theorem}

\begin{proof}
The upper bounds are given by Lemma~\ref{lem:three-upper}.
For the lower bounds, we apply Lemma~\ref{lem:compress}
to the following finite frames.

\emph{Confluence.}
Let $\F$ have points
$r,b_1,\ldots,b_k,a_1,\ldots,a_k,w$ and successor sets
\[
\begin{split}
 R(r)&=\{b_1,\ldots,b_k\},\\
 R(b_i)&=\{a_j:j\ne i\},\\
 R(a_i)&=R(w)=\{w\}.
\end{split}
\]
Condition \eqref{eq:CR} fails at $r$ but holds at every
other point.

Suppose $2^n<k$. Under any valuation of $P_n$, two
of the $a_i$ have the same colour. Since they have
identical successor sets, identifying them gives
a surjective bounded morphism preserving the valuation.
The merged point is a common successor of all the
$b_i$, so the resulting frame belongs to $\mathcal C_k$.
Hence $\rk(\mathcal C_k)>n$.

\emph{Density.}
Let $\F$ have points
$r,a_1,\ldots,a_k,b_1,\ldots,b_{k+1}$ and successor sets
\[
\begin{split}
 R(r)&=W\setminus\{r\},\\
 R(b_j)&=\{a_1,\ldots,a_k\},\\
 R(a_i)&=\{a_1,\ldots,a_k\}\cup\{b_j:j\ne i\}.
\end{split}
\]
The successors $b_1,\ldots,b_k$ of $r$ have no common
intermediate point as required by \eqref{eq:density}.
The condition holds at every other point: each $a_i$
is reflexive, and any $a_i$ can serve as an intermediate
point for any tuple of successors of a $b_j$.

Suppose $2^n\leq k$. Under any valuation of $P_n$,
two of the $b_j$ have the same colour. Since they
have identical successor sets, identifying them gives
a surjective bounded morphism preserving the valuation.
At least one of the identified points is $b_i$ for
some $i\leq k$. In the resulting frame, $a_i$ has every
successor of $r$ as a successor.
Thus the resulting frame belongs to $\mathcal D_k$,
and $\rk(\mathcal D_k)>n$.

\emph{Width.}
Let $\F$ have points $r,y_1,\ldots,y_{k+1},z$
and successor sets
\[
 R(r)=W,\qquad
 R(y_i)=\{y_i,z\},\qquad
 R(z)=\{z\}.
\]
This is a reflexive transitive frame in which $r$
has $k+1$ pairwise incomparable successors.

Suppose $2^n<k+2$. Under any valuation of $P_n$,
two of the points $y_1,\ldots,y_{k+1},z$ have the
same colour. Identifying them gives a surjective
bounded morphism preserving the valuation, since
their successor sets have the same image under
the quotient map.
The resulting frame is reflexive and transitive
and has width at most $k$.
Hence $\rk(\mathcal W_k)>n$.

All the frames used above are finite, and those used
for the width bound are reflexive and transitive.
This establishes the relative lower bounds.
Since the bounded morphisms are surjective, the lower
bounds also hold for theories in the universal language.
The upper bounds are given by single formulas in the
basic modal language. Thus the four ranks coincide.
\end{proof}

\begin{figure}[ht]
\centering
\begin{tikzpicture}[>=Stealth, every node/.style={font=\small},scale=.85]
\node (r) at (0,3) {$r$};
\foreach \i/\x in {1/-1.4,2/0,3/1.4} {
 \node (b\i) at (\x,2) {$b_\i$};
 \node (a\i) at (\x,.5) {$a_\i$};
 \draw[->] (r)--(b\i);}
\foreach \i in {1,2,3} \foreach \j in {1,2,3}
 {\ifnum\i=\j\else\draw[->] (b\i)--(a\j);\fi}
\node (w) at (0,-.5) {$w$};
\foreach \i in {1,2,3} \draw[->] (a\i)--(w);
\draw[->] (w) edge[loop below] (w);
\node at (0,-1.3) {Confluence: $k=3$};
\begin{scope}[xshift=6cm]
\node (r2) at (0,3) {$r$};
\node (y1) at (-1.4,1.4) {$y_1$};
\node (y2) at (0,1.4) {$y_2$};
\node (y3) at (1.4,1.4) {$y_3$};
\node (z) at (0,-.5) {$z$};
\foreach \i in {1,2,3} {
 \draw[->] (r2)--(y\i);
 \draw[->] (y\i)--(z);
 \draw[->] (y\i) edge[loop right] (y\i);}
\draw[->] (r2) edge[loop above] (r2);
\draw[->] (r2) .. controls (3.8,3.2) and (3.8,-.7) .. (z);
\draw[->] (z) edge[loop below] (z);
\node at (0,-1.3) {Width: $k=2$};
\end{scope}
\end{tikzpicture}
\caption{
}
\label{fig:cr-width}
\end{figure}

\begin{figure}[ht]
\centering
\begin{tikzpicture}[>=Stealth,every node/.style={font=\small}]
\node (r) at (0,2.5) {$r$};
\node (a1) at (-1.3,1.1) {$a_1$};
\node (a2) at (1.3,1.1) {$a_2$};
\node (b1) at (-2.5,-.7) {$b_1$};
\node (b2) at (0,-.7) {$b_2$};
\node (b3) at (2.5,-.7) {$b_3$};
\draw[->] (r)--(a1);
\draw[->] (r)--(a2);
\draw[->] (r) to[bend right=35] (b1);
\draw[->] (r)--(b2);
\draw[->] (r) to[bend left=35] (b3);
\draw[<->] (a1)--(a2);
\draw[->] (a1) edge[loop left] (a1);
\draw[->] (a2) edge[loop right] (a2);
\draw[->] (b1)--(a1);
\draw[->] (b2)--(a2);
\draw[<->] (b1)--(a2);
\draw[<->] (b2)--(a1);
\draw[<->] (b3)--(a1);
\draw[<->] (b3)--(a2);
\end{tikzpicture}
\caption{
}
\label{fig:density}
\end{figure}

\FloatBarrier

For $k=1$, the width condition is weak connectedness.
Thus weak connectedness requires two propositional
variables, even relative to finite reflexive transitive
frames and even in the universal language.

\subsection{Colourability}\label{sec:colour}

For $k\geq 1$, a frame $\F=(W,R)$ is $k$-colourable
if there is a map $c:W\to\{1,\ldots,k\}$ such that
$c(x)\ne c(y)$ whenever $xRy$.
Let $\mathcal N_k$ be the class of frames that are not
$k$-colourable.

The class $\mathcal N_k$ is not definable in the basic
modal language, even relative to finite frames.
Indeed, the disjoint union of an irreflexive complete
$(k+1)$-point frame and an isolated point belongs to
$\mathcal N_k$, but its generated subframe consisting
of the isolated point does not.

Balbiani et al.\ \cite[Section~5]{BalbianiEtAl2022}
show that the minimum number of variables required
to define $\mathcal N_k$ by a single formula in the
universal language is $\qceil{\log_2 k}$.
Their lower-bound proof also applies to theories.
Thus
\[
 \rk^{\mathsf U}(\mathcal N_k)
 =
 \rk^{\mathsf U,\mathrm f}(\mathcal N_k)
 =
 \qceil{\log_2 k}.
\]
The same ranks hold relative to finite frames.
We give an alternative lower-bound proof using
surjective bounded morphisms.

Let $m=\qceil{\log_2 k}$ and choose $k$ distinct
colour formulas $C_1,\ldots,C_k$ in $m$ variables.
The formula
\[
 \neg\left(
 \U\bigvee_{i=1}^k C_i
 \wedge
 \U\bigwedge_{i=1}^k(C_i\to\Box\neg C_i)
 \right)
\]
defines $\mathcal N_k$.

For the lower bound, suppose $2^n<k$ and let $\F$
be the irreflexive complete $k$-point frame.
Under any valuation of $P_n$, two distinct points
have the same colour.
Identifying these two points gives a surjective
bounded morphism preserving the valuation.
The resulting frame contains a reflexive point
and is therefore not $k$-colourable.
The lower bound follows from Lemma~\ref{lem:compress}.

\section{Undecidability of variable minimization}
\label{sec:undec}

Chagrov and Chagrova \cite{ChagrovChagrova2006} studied
algorithmic problems of correspondence theory, including
the recognition of first-order conditions requiring a
prescribed number of variables.
We consider the problem when a modal definition is also
given.
The question is whether the given definition can be
replaced by a theory with fewer variables per formula.

\begin{theorem}\label{thm:undec}
For every fixed $n\geq 0$, there is no algorithm which,
given a first-order sentence $\alpha$ in the frame signature
and a modal formula $\phi$ containing at most $n+1$
variables, with the promise that
$\operatorname{Mod}(\alpha)=\Fr(\phi)$, decides whether
this class is $\Ln$-definable.

The problem remains undecidable if the required definition
is restricted to a single formula, or if definitions in
the universal language are allowed.

In the reduction, the four ranks $\rk$, $\rk^{\mathrm f}$,
$\rk^{\mathsf U}$ and $\rk^{\mathsf U,\mathrm f}$ coincide
and take either the value $0$ or the value $n+1$.
\end{theorem}

\begin{proof}
We reduce from the domino problem, introduced by Wang
\cite[Section~4.1]{Wang1961} and shown undecidable by
Berger \cite{Berger1966}.
We use its formulation over $\mathbb N^2$
\cite{Robinson1971}.
An instance consists of a finite nonempty set $T$ of
tiles and horizontal and vertical compatibility relations
$H,V\subseteq T^2$.
A tiling is a function $\eta:\mathbb N^2\to T$ satisfying
\[
 \eta(i,j)H\eta(i+1,j),
 \qquad
 \eta(i,j)V\eta(i,j+1)
\]
for all $i,j\in\mathbb N$.

We first express the tiling constraints by a one-variable
formula over a single accessibility relation.

Let $I=T\cup\{h,v\}$, where $h,v\notin T$ and $h\ne v$,
let $m=|I|$, and choose a bijection
$\ell:I\to\{1,\ldots,m\}$.
Define
\[
 E_i=\Diamond^i\top\land\neg\Diamond^{i+1}\top
\]
and, for each $a\in I$,
\[
 L_a=\Diamond^{m+2}\top
       \land\Diamond E_{\ell(a)}
       \land\bigwedge_{b\in I\setminus\{a\}}
                   \neg\Diamond E_{\ell(b)}.
\]
The formulas $L_a$ are pairwise inconsistent.
Let
\[
 C=\bigvee_{t\in T}L_t.
\]
We call the points satisfying $C$ cells.
For $a\in\{h,v\}$, let
\[
 \langle a\rangle\psi
 =\Diamond(L_a\land\Diamond(C\land\psi)),
 \qquad
 [a]\psi=\neg\langle a\rangle\neg\psi.
\]
These modalities correspond to the relations $R_a$
defined by
\[
 R_a(x,y)
 \quad\Longleftrightarrow\quad
 C(y)\land\exists z(Rxz\land L_a(z)\land Rzy),
\]
where the variable-free modal formulas are read as
their first-order translations.

Define
\begin{align*}
 A(p)=C\to\bigl(
 &\langle h\rangle\top\land\langle v\rangle\top\\
 &\land(\langle h\rangle p\to[h]p)
       \land(\langle v\rangle p\to[v]p)\\
 &\land(\langle h\rangle\langle v\rangle p
       \leftrightarrow
       \langle v\rangle\langle h\rangle p)
 \bigr)
\end{align*}
and
\[
 B=\bigwedge_{t\in T}
 \left(
 L_t\to
 \left(
 [h]\bigvee_{tHs}L_s
 \land
 [v]\bigvee_{tVs}L_s
 \right)
 \right).
\]
Let $\Gamma(p)=A(p)\land B$.

Validity of $\Gamma(p)$ is effectively first-order
definable.
The first two conjuncts in the consequent of $A(p)$
require each cell to have an $R_h$-successor and an
$R_v$-successor.
Validity of $\langle a\rangle p\to[a]p$ requires
each cell to have at most one $R_a$-successor,
since any two distinct successors can be distinguished
by a valuation of $p$.
Thus $R_h$ and $R_v$ restricted to cells determine
total functions $f$ and $g$, respectively.

Under these conditions, the last conjunct in the
consequent of $A(p)$ is valid at a cell $x$ if and only
if $g(f(x))=f(g(x))$.
Finally, $B$ expresses the horizontal and vertical
compatibility conditions and is variable-free.
All these conditions are first-order expressible.

\medskip
\noindent
\emph{Claim.}
There is a frame validating $\Gamma(p)$ and containing
a cell if and only if the domino instance has a tiling.

\medskip
Suppose such a frame exists, and let $x$ be a cell.
For each $(i,j)\in\mathbb N^2$, let $\eta(i,j)$ be
the unique tile $t$ such that $L_t$ holds at
$f^i(g^j(x))$.
Since $f$ and $g$ commute, $B$ ensures that both
compatibility conditions hold.
Thus $\eta$ is a tiling.
Injectivity of the map $(i,j)\mapsto f^i(g^j(x))$
is not required.

Conversely, given a tiling $\eta$, take points
$x_{ij},h_{ij},v_{ij}$ for $i,j\in\mathbb N$, with
edges
\[
 x_{ij}Rh_{ij}Rx_{i+1,j},
 \qquad
 x_{ij}Rv_{ij}Rx_{i,j+1}.
\]
Attach to each of these points a fresh finite chain
whose first point is an immediate successor of the
original point and has height $\ell(a)$, where $a$
is respectively $\eta(i,j)$, $h$ or $v$.
No other edges are added.

The original points have arbitrarily long paths,
and each has exactly one successor of finite height,
with the prescribed height $\ell(a)$.
Thus the original points satisfy precisely their
intended formulas $L_a$, whereas the new chain points
satisfy none of the $L_a$.
The two functions on cells advance the corresponding
coordinates, and the compatibility conditions hold
by the choice of $\eta$.
Hence the frame validates $\Gamma(p)$.
This proves the claim.

\medskip
Let $q=2^n$ and $D=\Box\bot$.
Choose $q+1$ distinct colour formulas
$C_1,\ldots,C_{q+1}$ in $n+1$ variables.
Define
\[
 \delta_n=C\to
 \neg\bigwedge_{j=1}^{q+1}\Diamond(D\land C_j),
 \qquad
 \Phi=\Gamma(p_1)\land\delta_n.
\]
The first-order correspondent of $\delta_n$ says
that every cell has at most $q$ dead-end successors.
Indeed, the colour formulas are pairwise inconsistent,
and any $q+1$ distinct dead-end successors can be
assigned these colours.
Explicitly, the condition is
\[
 \forall x\forall y_1\cdots\forall y_{q+1}
 \left(
 C(x)\land
 \bigwedge_{j=1}^{q+1}(Rxy_j\land D(y_j))
 \to
 \bigvee_{i<j}y_i=y_j
 \right).
\]
Taking the conjunction of the first-order correspondents
of $\Gamma(p_1)$ and $\delta_n$ gives a computable
first-order sentence $\alpha$ such that
\[
 \operatorname{Mod}(\alpha)=\Fr(\Phi).
\]
The formula $\Phi$ contains at most $n+1$ variables,
including when $n=0$.

Suppose first that the domino instance has no tiling.
By the claim, every frame validating $\Phi$ has no cells.
Conversely, all the constraints in $\Phi$ hold vacuously
on frames without cells.
Thus $\Fr(\Phi)=\Fr(\neg C)$, and the class is definable
by a variable-free formula.

Now suppose that the domino instance has a tiling.
Take the frame constructed in the proof of the claim
and add $q+1$ fresh dead ends as immediate successors
of $x_{00}$, obtaining a frame $\F$.
Since $E_0=D$ and all the labels use positive finite
heights, the added points do not alter the truth of
any $L_a$ at the original points or either of the
derived relations on cells.
Thus $\F\models\Gamma(p_1)$ but
$\F\not\models\delta_n$.

Under any valuation of $P_n$ on $\F$, two of the
$q+1$ added dead ends have the same colour.
Identify these two points and keep every other point
separate.
Since the identified points have identical successor
sets, the quotient map is a surjective bounded morphism
preserving the valuation.

The quotient still validates $\Gamma(p_1)$.
It also validates $\delta_n$, since $x_{00}$ now has
exactly $q$ dead-end successors and every other cell
has none.
Hence the quotient belongs to $\Fr(\Phi)$.

By Lemma~\ref{lem:compress}, $\Fr(\Phi)$ is not
$\Ln$-definable, even in the universal language.
Since $\Phi$ contains at most $n+1$ variables,
all four ranks of $\Fr(\Phi)$ are $n+1$.

Consequently, all four ranks are $0$ if the domino
instance has no tiling, and $n+1$ if it has a tiling.
An algorithm deciding any of the stated problems
would decide the domino problem.
\end{proof}

The promise in Theorem~\ref{thm:undec} is important.
The undecidability of recognizing first-order conditions
of exact variable rank in the unrestricted input space
(cf.\ \cite[Theorem~18]{ChagrovChagrova2006}) does not
by itself imply undecidability when a modal definition
is also given.
The reduction above supplies both definitions, with
the modal definition containing at most $n+1$ variables,
and its lower bound excludes even infinite theories
in the universal language.

\section{Concluding remarks}

We have shown that the Goldblatt--Thomason theorems
can be adapted to languages with finitely many
propositional variables by replacing reflection of
ultrafilter extensions with reflection of localizations.
In the variable-free case, we obtain a characterization
for modally definable classes without assuming closure
under ultrafilter extensions, thereby answering a
question of Goldblatt concerning constant modal logics.

We also show that definability by theories and by single
formulas may differ both in expressive power and in the
number of variables required.
Finally, we prove that variable minimization is
undecidable even when both a first-order and a modal
definition are given.

\appendix

\section{On the expressive richness of the variable-free fragment}
\label{app:counting}

One reason to study 0-variable frame definability is that
the absence of propositional variables does not make the
modal language expressively trivial.
Without propositional variables, classical propositional
logic has just two equivalence classes of formulas.
The modal language behaves quite differently: even at
small modal depths, variable-free formulas define many
distinct classes of frames.

Let $f(d)$ be the number of frame classes definable by
variable-free formulas of modal depth at most $d$.
We use the finite-depth types of
Section~\ref{sec:variable-free}, omitting the
colour component, which is always empty:
\[
T_0=\{*\},\qquad T_{d+1}=\Pow(T_d).
\]
Since every type is realizable and has a characteristic
formula, there are exactly $2^{|T_d|}$ logical equivalence
classes of variable-free formulas of modal depth at most $d$.
However, logically inequivalent formulas may define the
same class of frames.

For $d\geq 1$, let $\pi_d:T_d\to T_{d-1}$ be the
truncation map defined recursively by
\[
\pi_1(t)=*,\qquad
\pi_{d+1}(t)=\{\pi_d(s):s\in t\}.
\]
We call a set $A\subseteq T_d$ coherent if
\[
\bigcup_{t\in A}t\subseteq\pi_d[A].
\]
At depth zero, both subsets of $T_0$ are coherent.

\begin{proposition}\label{prop:count}
The frame classes definable by 0-variable formulas
of modal depth at most $d$ are in bijection with
the coherent subsets of $T_d$.
In particular,
\[
f(0)=2,\qquad f(1)=4,\qquad
f(2)=10,\qquad f(3)=16198.
\]
\end{proposition}

\begin{proof}
At depth zero, the only definable classes are the empty
class and the class of all frames.
Let $d\geq 1$.

The depth-$d$ spectrum of a frame is the set of
depth-$d$ types realized in it.
Every such spectrum is coherent: if a point has type
$t$ and $s\in t$, then some successor has depth-$(d-1)$
type $s$, and its depth-$d$ type truncates to $s$.

Conversely, let $A$ be a nonempty coherent subset of $T_d$.
Construct a finite frame with one point $w_t$ for each
$t\in A$.
For each $t\in A$ and each $s\in t$, choose a type
$t_s\in A$ such that $\pi_d(t_s)=s$, and add an edge
from $w_t$ to $w_{t_s}$.
Such a choice exists by coherence.
Induction on $j\leq d$ shows that the depth-$j$ type
of $w_t$ is the truncation of $t$ to depth $j$.
Thus $A$ is the depth-$d$ spectrum of this frame.

For $B\subseteq T_d$, let
\[
\varphi_B=\bigvee_{t\in B}\tau_t.
\]
A frame validates $\varphi_B$ if and only if its
depth-$d$ spectrum is contained in $B$.
Since unions of coherent sets are coherent, the union
of all coherent subsets of $B$ is its largest coherent
subset.
Replacing $B$ by this subset leaves the class of
frames validating $\varphi_B$ unchanged.

Distinct coherent subsets define distinct frame classes.
Indeed, if $A$ and $B$ are coherent and, say,
$A\not\subseteq B$, a finite frame with spectrum $A$
validates $\varphi_A$ but not $\varphi_B$.
The empty coherent set defines the empty class, since
frames are assumed to be nonempty.
This establishes the bijection.

For $d\geq 2$, partition the coherent subsets $A$
according to their images $U=\pi_d[A]$.
For each $u\in U$, we must choose a nonempty collection
of types $t\subseteq U$ satisfying $\pi_d(t)=u$.
The number of such types is
\[
v(u,U)=
\prod_{y\in u}
\left(2^{|U\cap\pi_{d-1}^{-1}(y)|}-1\right).
\]
Indeed, for each $y\in u$, we choose a nonempty subset
of $U\cap\pi_{d-1}^{-1}(y)$, and take the union of
these subsets.

The choices for distinct $u\in U$ are independent.
Hence
\[
f(d)=
\sum_{U\subseteq T_{d-1}}
\prod_{u\in U}\left(2^{v(u,U)}-1\right).
\]
For $d=0,1$, the counts follow directly.
Evaluating the sum at $d=2,3$ gives $10$ and $16198$,
respectively.
\end{proof}

Thus, already at modal depth three, variable-free
formulas define $16{,}198$ distinct classes of frames.

\end{document}